\documentclass[11pt,reqno]{amsart}
\usepackage[T1]{fontenc}
\usepackage{lmodern}
\usepackage{amsmath,amssymb,mathtools}
\usepackage{microtype}
\usepackage[hidelinks]{hyperref}
\newtheorem{theorem}{Theorem}
\newcommand{\C}{\mathbb C}
\newcommand{\N}{\mathbb N}
\newcommand{\R}{\mathbb R}
\newcommand{\norm}[1]{\lVert #1\rVert}
\title{The spectrum of the backward shift on sequence ideals}
\author{Daniel Pellegrino}
\address{Departamento de Matem\'atica, Universidade Federal da Para\'iba, Jo\~ao Pessoa, PB, Brazil}
\email{daniel.pellegrino@academico.ufpb.br}
\author{Anselmo Raposo Jr.}
\address{Departamento de Matem\'atica, Universidade Federal do Maranh\~ao, S\~ao Lu\'is, MA, Brazil}
\email{anselmo.junior@ufma.br}
\author{Joedson Santos}
\address{Departamento de Matem\'atica, Universidade Federal da Para\'iba, Jo\~ao Pessoa, PB, Brazil}
\email{joedson.santos@academico.ufpb.br}
\subjclass[2020]{47A10, 47B37, 46B45}
\keywords{Backward shift, spectrum, shift-monotone sequence ideal}
\begin{document}
\begin{abstract}
We settle Problem~3 posed by Albrecht Pietsch in 2023 by proving that the spectrum of the backward shift on every complex quasi-Banach shift-monotone sequence ideal is a closed disk centered at the origin.
\end{abstract}
\maketitle

\section{Introduction}
Let $\N=\{1,2,\ldots\}$ and $\N_0=\{0,1,2,\ldots\}$. Let $\ell_\infty=\ell_\infty(\N_0)$ denote the space of bounded complex sequences, endowed with the norm
\[
 \norm{u}_\infty=\sup_{k\in\N_0}|u_k|,
 \qquad u=(u_k)_{k\in\N_0}\in\ell_\infty.
\]
The forward and backward shifts on $\ell_\infty$ are given by
\begin{align*}
 S_+:\ell_\infty&\longrightarrow\ell_\infty, &
 S_+(u_0,u_1,u_2,\ldots)&=(0,u_0,u_1,\ldots),\\
 S_-:\ell_\infty&\longrightarrow\ell_\infty, &
 S_-(u_0,u_1,u_2,\ldots)&=(u_1,u_2,u_3,\ldots).
\end{align*}
The forward shift inserts a zero at the beginning of a sequence, whereas the backward shift deletes its first coordinate. Thus $S_-S_+=I_{\ell_\infty}$, but $S_+S_-\ne I_{\ell_\infty}$, where $I_{\ell_\infty}$ is the identity on $\ell_\infty$. In particular, $S_-$ is not injective, since it annihilates $e_0=(1,0,0,\ldots)$.

A quasi-norm on a complex vector space $X$ is a function $\norm{\cdot}_X:X\to[0,\infty)$ which vanishes only at zero, satisfies $\norm{\alpha x}_X=|\alpha|\norm{x}_X$ for $\alpha\in\C$ and $x\in X$, and satisfies
\[
 \norm{x+y}_X\le K(\norm{x}_X+\norm{y}_X)\qquad(x,y\in X)
\]
for some fixed $K\ge1$. A sequence $(x_n)_{n\ge1}$ in $X$ is Cauchy if $\norm{x_n-x_m}_X\to0$ as $n,m\to\infty$. A quasi-Banach space is a quasi-normed space in which every Cauchy sequence converges; the Banach case corresponds to a complete normed space, for which one can take $K=1$.

Let $X$ be a complex quasi-Banach space and let $T:X\to X$ be a bounded linear operator, that is, $\norm{Tx}_X\le C\norm{x}_X$ for all $x\in X$ and some $C\ge0$. The \emph{spectrum} of $T$ is the set
\[
 \sigma(T)=\{\lambda\in\C:\lambda I_X-T\text{ has no bounded inverse}\},
\]
where $I_X:X\to X$ is given by $I_Xx=x$. A bounded inverse of $\lambda I_X-T$ is a bounded linear operator $R:X\to X$ satisfying $R(\lambda I_X-T)=(\lambda I_X-T)R=I_X$. By the bounded inverse theorem, $\lambda\notin\sigma(T)$ if and only if, for every $f\in X$, the equation
\[
 \lambda u-Tu=f
\]
has a unique solution $u\in X$. A scalar $\lambda$ is an eigenvalue if $Tu=\lambda u$ for some nonzero $u\in X$. In finite dimensions, the spectrum is precisely the set of eigenvalues of $T$; in infinite dimensions, failure of surjectivity can also produce spectral points. When the spectrum is nonempty, its spectral radius is defined by
\[
 r(T)=\sup\{ |\lambda|:\lambda\in\sigma(T)\}.
\]

For $u,f\in\ell_\infty$ and $\lambda\in\C$, the equation $(\lambda I_{\ell_\infty}-S_-)u=f$ takes the form
\begin{equation}\label{eq:introrec}
 u_{k+1}=\lambda u_k-f_k,\qquad k\in\N_0.
\end{equation}
Once $u_0$ has been chosen, the remaining coordinates are determined by the recurrence. Successive substitution gives
\[
 u_k=\lambda^k u_0-\sum_{j=0}^{k-1}\lambda^{k-1-j}f_j,
 \qquad k\ge1.
\]
We use the convention $\lambda^0=1$ for every $\lambda\in\C$. For $k=1$ the formula is exactly \eqref{eq:introrec} with $k=0$. If it holds for an integer $k\ge1$, then
\begin{align*}
 u_{k+1}&=\lambda u_k-f_k\\
 &=\lambda^{k+1}u_0-\sum_{j=0}^{k-1}\lambda^{k-j}f_j-f_k\\
 &=\lambda^{k+1}u_0-\sum_{j=0}^{k}\lambda^{k-j}f_j.
\end{align*}
In particular, when $f=0$, the solutions are scalar multiples of the geometric sequence $(1,\lambda,\lambda^2,\ldots)$. Whether $\lambda$ is an eigenvalue of the backward shift therefore depends on the sequence space.

In connection with traces on operator ideals, Pietsch studied the shifts on a class of spaces called shift-monotone sequence ideals. The definition of these spaces uses the \emph{ordering numbers}
\begin{equation}\label{eq:ordering}
 o_k(u)=\sup_{j\ge k}|u_j|,\qquad u\in\ell_\infty,\quad k\in\N_0.
\end{equation}
In particular, $o_0(u)=\norm{u}_\infty$ and $o_{k+1}(u)\le o_k(u)$.

A \emph{shift-monotone sequence ideal} is a nonzero proper linear subspace $Z$ of $\ell_\infty$ (see \cite[Section~1.2]{Pietsch2023}) such that $S_+(Z)\subseteq Z$ and
\begin{equation}\label{eq:solid}
 \left.\begin{gathered}v\in Z,\quad u\in\ell_\infty,\\ o_k(u)\le o_k(v)\quad(k\in\N_0)\end{gathered}\right\}
 \quad\Longrightarrow\quad u\in Z.
\end{equation}
Since $Z\ne\{0\}$, there exists $w\in Z$ with $o_0(w)>0$. For $k=0$ we have $o_0(o_0(w)e_0)=o_0(w)$, and for $k\ge1$ we have $o_k(o_0(w)e_0)=0\le o_k(w)$. Hence \eqref{eq:solid} gives $o_0(w)e_0\in Z$, and division by $o_0(w)>0$ gives $e_0\in Z$. For $j\in\N_0$, let $e_j$ be the sequence with a single $1$ at position $j$ and zeros elsewhere. For any linear map $A$ from a vector space $E$ into itself, we use $A^0=I_E$ and $A^{n+1}=AA^n$ for $n\in\N_0$, where $I_E$ is the identity on $E$. Then $e_j=S_+^je_0\in Z$ by forward-shift invariance. Thus every finitely supported sequence belongs to $Z$.

A quasi-normed shift-monotone sequence ideal is such an ideal equipped with a quasi-norm $\norm{\cdot}_Z$ satisfying $\norm{e_0}_Z=1$, for which the restriction $S_+|_Z:Z\to Z$ is bounded and the following implication holds:
\begin{equation}\label{eq:normsolid}
 \left.\begin{gathered}u,v\in Z,\\ o_k(u)\le o_k(v)\quad(k\in\N_0)\end{gathered}\right\}
 \quad\Longrightarrow\quad \norm{u}_Z\le\norm{v}_Z.
\end{equation}
If $Z$ is complete in this quasi-norm, it is called a quasi-Banach shift-monotone sequence ideal. For example, the space $c_0$ of null sequences with the supremum norm belongs to this class. Indeed, $v\in c_0$ implies $o_k(v)\to0$ as $k\to\infty$. If $o_k(u)\le o_k(v)$ for all $k$, then $|u_k|\le o_k(u)\le o_k(v)\to0$, so $u\in c_0$. The norm inequality follows from $o_0(u)\le o_0(v)$, and the forward shift is an isometry on $c_0$.

Every such ideal is contained in $c_0$. For $v\in Z$, put $d=\inf_{k\in\N_0}o_k(v)$. If $d>0$, then for any $u\in\ell_\infty$ and every $k\in\N_0$,
\[
 o_k(u)\le\norm u_\infty\le\frac{\norm u_\infty}{d}o_k(v)
 =o_k\left(\frac{\norm u_\infty}{d}v\right).
\]
The sequence $(\norm u_\infty/d)v$ belongs to $Z$, so \eqref{eq:solid} implies $u\in Z$. This contradicts the assumption that $Z$ is a proper subspace of $\ell_\infty$. Hence $d=0$, and the decreasing sequence $o_k(v)$ tends to zero. Since $|v_k|\le o_k(v)$, it follows that $v_k\to0$.

For each $u\in Z$, $o_0(\norm u_\infty e_0)=o_0(u)$ and $o_k(\norm u_\infty e_0)=0\le o_k(u)$ for $k\ge1$. By \eqref{eq:normsolid} and $\norm{e_0}_Z=1$,
\begin{equation}\label{eq:embedding}
 \norm u_\infty=\norm{\norm u_\infty e_0}_Z\le\norm u_Z.
\end{equation}

Both shifts act on $Z$. Indeed, for every $u\in Z$ and $k\in\N_0$,
\[
 o_k(S_-u)=o_{k+1}(u)\le o_k(u).
\]
It follows from \eqref{eq:solid} and \eqref{eq:normsolid} that $S_-u\in Z$ and $\norm{S_-u}_Z\le\norm{u}_Z$. We denote the restrictions to $Z$ by $S_+$ and $S_-$ as well. In particular, the backward shift is a contraction. For $Z=c_0$, the geometric sequence $(1,\lambda,\lambda^2,\ldots)$ belongs to $Z$ whenever $|\lambda|<1$, so every such $\lambda$ is an eigenvalue of the backward shift. In a general shift-monotone sequence ideal, however, membership of this sequence in $Z$ cannot be inferred from $|\lambda|<1$ alone.

In 2018, Pietsch \cite[Theorem~1.1]{Pietsch2018} established that the spectrum of the forward shift on every complex quasi-Banach shift-monotone sequence ideal $Z$ is a closed disk centered at the origin; more precisely,
\[
 \sigma(S_+)=\{\lambda\in\C:|\lambda|\le r(S_+)\}.
\]
The corresponding assertion for the backward shift was left open by Pietsch in 2023:

\medskip
\noindent\textbf{Problem (Pietsch \cite[Problem~3]{Pietsch2023}).}
Is the spectrum of the backward shift on every complex quasi-Banach shift-monotone sequence ideal a closed disk centered at the origin?
\medskip

\begin{theorem}\label{thm:main}
Let $Z$ be a complex quasi-Banach shift-monotone sequence ideal. Then
\[
 \sigma(S_-)=\{\lambda\in\C:|\lambda|\le r(S_-)\}.
\]
\end{theorem}

\section{Preliminaries on the resolvent}\label{sec:resolvent}
Let $\mathcal L(Z)$ denote the space of bounded linear operators $A:Z\to Z$, with operator quasi-norm
\[
 \norm A=\sup_{\norm u_Z\le1}\norm{Au}_Z.
\]
For $A,D\in\mathcal L(Z)$, we have $\norm{ADu}_Z\le\norm A\norm D\norm u_Z$ for all $u\in Z$. Taking the supremum over the unit ball gives
\begin{equation}\label{eq:product}
 \norm{AD}\le\norm A\norm D.
\end{equation}
The set $\rho(A)=\C\setminus\sigma(A)$ is called the resolvent set of $A$. 

By the Aoki--Rolewicz theorem \cite{Aoki1942,Rolewicz1957}, there exist $p\in(0,1]$, constants $a,b>0$ and an equivalent $p$-norm $\norm{\cdot}_*$ on $Z$ satisfying
\[
 a\norm u_Z\le\norm u_*\le b\norm u_Z,
 \qquad \norm{u+v}_*^p\le\norm u_*^p+\norm v_*^p
 \quad(u,v\in Z).
\]
A quasi-norm with the latter property is called a $p$-norm. The equivalence implies that a sequence is Cauchy for $\norm{\cdot}_*$ if and only if it is Cauchy for $\norm{\cdot}_Z$, and that convergence in one quasi-norm is equivalent to convergence in the other. Thus $Z$ is complete for $\norm{\cdot}_*$. The operator quasi-norm induced by $\norm{\cdot}_*$ is defined by
\[
 \norm A_{*,\mathrm{op}} = \sup_{\norm u_*\le1}\norm{Au}_*,\qquad A\in\mathcal L(Z).
\]
For $u\in Z$, the inequalities
\begin{align*}
 \norm{Au}_*&\le b\norm{Au}_Z\le (b/a)\norm A\norm u_*,\\
 \norm{Au}_Z&\le a^{-1}\norm{Au}_*\le (b/a)\norm A_{*,\mathrm{op}}\norm u_Z
\end{align*}
give
\begin{equation}\label{eq:equiv}
 (a/b)\norm A\le\norm A_{*,\mathrm{op}}\le (b/a)\norm A.
\end{equation}
For $A,D\in\mathcal L(Z)$ and $\norm u_*\le1$,
\[
 \norm{(A+D)u}_*^p\le\norm{Au}_*^p+\norm{Du}_*^p
 \le\norm A_{*,\mathrm{op}}^p+\norm D_{*,\mathrm{op}}^p.
\]
Taking the supremum over $\norm u_*\le1$ gives $\norm{A+D}_{*,\mathrm{op}}^p\le\norm A_{*,\mathrm{op}}^p+\norm D_{*,\mathrm{op}}^p$. Absolute homogeneity and separation of points follow from the corresponding properties on $Z$, so $\norm{\cdot}_{*,\mathrm{op}}$ is a $p$-norm on $\mathcal L(Z)$.

To prove completeness, let $(A_j)_{j\ge1}$ be Cauchy in $\norm{\cdot}_{*,\mathrm{op}}$. For each $u\in Z$,
\[
 \norm{A_ju-A_lu}_*\le\norm{A_j-A_l}_{*,\mathrm{op}}\norm u_*,
\]
so $Au=\lim_{j\to\infty}A_ju$ exists in $Z$. This defines a map $A:Z\to Z$. For $u,v\in Z$ and $\alpha,\beta\in\C$, the $p$-triangle inequality gives
\[
 \norm{\alpha A_j u+\beta A_j v-\alpha Au-\beta Av}_*^p
 \le |\alpha|^p\norm{A_j u-Au}_*^p+|\beta|^p\norm{A_j v-Av}_*^p\to0.
\]
Since $A_j(\alpha u+\beta v)=\alpha A_j u+\beta A_j v$, uniqueness of the limit gives $A(\alpha u+\beta v)=\alpha Au+\beta Av$. Given $\varepsilon>0$, choose $j_0$ such that $\norm{A_j-A_l}_{*,\mathrm{op}}\le\varepsilon$ for $j,l\ge j_0$. For $j\ge j_0$,
\[
 \norm{A_ju-Au}_*^p
 \le\varepsilon^p\norm u_*^p+\norm{A_lu-Au}_*^p
 \qquad(l\ge j_0).
\]
Letting $l\to\infty$ gives $\norm{A_ju-Au}_*\le\varepsilon\norm u_*$. In particular,
\[
 \norm{Au}_*^p\le(\norm{A_{j_0}}_{*,\mathrm{op}}^p+\varepsilon^p)\norm u_*^p,
\]
so $A\in\mathcal L(Z)$ and $\norm{A_j-A}_{*,\mathrm{op}}\le\varepsilon$ for $j\ge j_0$.

If $(D_n)_{n\ge0}$ is a sequence in $\mathcal L(Z)$ with $\norm{D_n}\le Cq^n$, where $C>0$ and $0<q<1$, then for integers $M>N\ge0$,
\begin{align}
 \left\|\sum_{n=N+1}^M D_n\right\|_{*,\mathrm{op}}^p
 &\le\sum_{n=N+1}^M\norm{D_n}_{*,\mathrm{op}}^p\notag\\
 &\le (bC/a)^p\sum_{n=N+1}^M q^{np}\notag\\
 &\le (bC/a)^p\frac{q^{(N+1)p}}{1-q^p}.
 \label{eq:geometric}
\end{align}
Completeness and \eqref{eq:equiv} imply that $\sum_{n=0}^\infty D_n$ converges in the operator quasi-norm. In particular, if $\norm A<1$, choose $q\in(\norm A,1)$. By \eqref{eq:product}, induction gives $\norm{A^n}\le\norm{A}^n\le q^n$ for $n\ge1$, and $\norm{A^0}=1$. With $D_n=A^n$ and $C=1$, \eqref{eq:geometric} implies that $Q_N=\sum_{n=0}^N A^n$ converges to some $Q\in\mathcal L(Z)$. The identities
\[
 (I_Z-A)Q_N=Q_N(I_Z-A)=I_Z-A^{N+1}
\]
and \eqref{eq:product} give $(I_Z-A)Q=Q(I_Z-A)=I_Z$, because $\norm{A^{N+1}}\le\norm{A}^{N+1}\to0$. For example, $\norm{(I_Z-A)(Q_N-Q)}\le\norm{I_Z-A}\norm{Q_N-Q}\to0$, and the right product converges by the same product estimate. Thus $Q$ is a bounded two-sided inverse of $I_Z-A$.

For $|\mu|>\norm A$, the factorization $\mu I_Z-A=\mu(I_Z-\mu^{-1}A)$ shows that $\mu\in\rho(A)$. If $\lambda\in\rho(A)$, write $R=(\lambda I_Z-A)^{-1}$. Whenever $|\mu-\lambda|\norm R<1$, the identity
\[
 \mu I_Z-A=(\lambda I_Z-A)(I_Z+(\mu-\lambda)R)
\]
expresses $\mu I_Z-A$ as a product of two invertible operators. Therefore $\rho(A)$ is open and $\sigma(A)$ is closed and bounded.

\section{Proof of Theorem~\ref{thm:main}}
Write $B=S_-:Z\to Z$. Since $Be_0=0$, we have $0\in\sigma(B)$. By Section~\ref{sec:resolvent}, $\sigma(B)$ is closed and bounded; hence $r(B)$ is finite and $r(B)\le\norm B\le1$. For each $\theta\in\R$, the map
\[
 U_\theta:Z\to Z,\qquad U_\theta u=(e^{ik\theta}u_k)_{k\in\N_0},
\]
is well defined by \eqref{eq:solid}, since
\[
 o_k(U_\theta u)=\sup_{j\ge k}|e^{ij\theta}u_j|=o_k(u)
 \qquad(k\in\N_0).
\]
Applying \eqref{eq:normsolid} in both directions gives $\norm{U_\theta u}_Z=\norm u_Z$. The identities $U_{-\theta}U_\theta=U_\theta U_{-\theta}=I_Z$ give surjectivity and identify its inverse. Moreover, for $u\in Z$ and $k\in\N_0$,
\[
 (U_{-\theta}BU_\theta u)_k=e^{-ik\theta}e^{i(k+1)\theta}u_{k+1}
 =e^{i\theta}(Bu)_k.
\]
Thus $\lambda I_Z-B$ is invertible if and only if
\[
 U_{-\theta}(\lambda I_Z-B)U_\theta
 =e^{i\theta}(e^{-i\theta}\lambda I_Z-B)
\]
is invertible. Hence, for $\lambda\in\C$ and $\theta\in\R$,
\begin{equation}\label{eq:rotation}
 \lambda\in\sigma(B)\quad\Longleftrightarrow\quad e^{-i\theta}\lambda\in\sigma(B).
\end{equation}

\subsection*{Positivity of the resolvent}
Suppose that $\lambda>0$ belongs to $\rho(B)$ and write $R_\lambda=(\lambda I_Z-B)^{-1}:Z\to Z$. We prove that $R_\lambda$ is positive, meaning that it maps sequences with nonnegative real coordinates to sequences of the same kind. Let $u\in Z$ have nonnegative coordinates and set $v=R_\lambda u$. For the conjugate sequence $\overline v=(\overline{v_k})_{k\in\N_0}$, we have $o_k(\overline v)=o_k(v)$ for all $k\in\N_0$. Hence $\overline v\in Z$ by \eqref{eq:solid}. Since $\lambda$ and $u$ are real, $(\lambda I_Z-B)\overline v=u$. Injectivity of $\lambda I_Z-B$ gives $v=\overline v$. In coordinates,
\begin{equation}\label{eq:recurrence}
 v_{k+1}=\lambda v_k-u_k\le\lambda v_k,\qquad k\in\N_0.
\end{equation}
If $v_m<0$ for some $m\in\N_0$, then $v_{m+j}\le\lambda^j v_m<0$ for every $j\in\N_0$. Indeed, the claim holds for $j=0$, and if it holds for $j$, then \eqref{eq:recurrence} gives
\[
 v_{m+j+1}\le\lambda v_{m+j}\le\lambda^{j+1}v_m<0.
\] Consequently,
\[
 \lambda^j\le \frac{|v_{m+j}|}{|v_m|}\le\frac{\norm v_\infty}{|v_m|},\qquad j\in\N_0.
\]
The geometric sequence $g=(\lambda^j)_{j\in\N_0}$ is therefore bounded and
\[
 o_k(g)=\sup_{j\ge k}\lambda^j\le\frac{\sup_{j\ge k}|v_{m+j}|}{|v_m|}=\frac{o_k(B^m v)}{|v_m|},\qquad k\in\N_0.
\]
Since $B^m v\in Z$, \eqref{eq:solid} implies that $g\in Z$. But $g_0=1$ and $(Bg)_j=g_{j+1}=\lambda^{j+1}=\lambda g_j$ for all $j\in\N_0$, so $Bg=\lambda g$, contradicting $\lambda\in\rho(B)$. We conclude that $v_k\ge0$ for every $k\in\N_0$.

By \eqref{eq:recurrence}, $v_k=\lambda^{-1}u_k+\lambda^{-1}v_{k+1}$. Iteration gives
\begin{equation}\label{eq:iterate}
 v_k=\sum_{j=0}^n\lambda^{-j-1}u_{k+j}+\lambda^{-n-1}v_{k+n+1},
 \qquad k,n\in\N_0.
\end{equation}
For $n=0$, this is the identity just obtained. If \eqref{eq:iterate} holds for $n$, the remainder satisfies
\begin{align*}
 \lambda^{-n-1}v_{k+n+1}
 &=\lambda^{-n-1}(\lambda^{-1}u_{k+n+1}+\lambda^{-1}v_{k+n+2})\\
 &=\lambda^{-n-2}u_{k+n+1}+\lambda^{-n-2}v_{k+n+2}.
\end{align*}
Substitution gives \eqref{eq:iterate} for $n+1$.
All terms on the right of \eqref{eq:iterate} are nonnegative. Dropping the remainder gives
\begin{equation}\label{eq:partialbound}
 \sum_{j=0}^n\lambda^{-j-1}u_{k+j}\le (R_\lambda u)_k,
 \qquad k,n\in\N_0,\quad u\in Z,\quad u_k\ge0\ (k\in\N_0).
\end{equation}

\subsection*{Construction of the inverse at larger moduli}
Fix $\mu\in\C$ with $|\mu|>\lambda$. Given $f\in Z$, consider the equation $(\mu I_Z-B)w=f$.

The sequence $|f|=(|f_k|)_{k\in\N_0}$ belongs to $Z$ because $o_h(|f|)=o_h(f)$ for all $h\in\N_0$. By \eqref{eq:normsolid}, applied in both directions, $\norm{|f|}_Z=\norm f_Z$. Set
\[
 v=R_\lambda|f|\in Z.
\]
Positivity of $R_\lambda$ gives $v_k\ge0$ for every $k\in\N_0$. Since $|\mu|>\lambda>0$, for every $k,n\in\N_0$ we have
\begin{align}
 \sum_{j=0}^n|\mu^{-j-1}f_{k+j}|
 &=\sum_{j=0}^n|\mu|^{-j-1}|f_{k+j}|\notag\\
 &\le\sum_{j=0}^n\lambda^{-j-1}|f_{k+j}|\notag\\
 &\le v_k,\label{eq:absbound}
\end{align}
The last inequality follows from \eqref{eq:partialbound} with $u=|f|$. The partial sums on the left of \eqref{eq:absbound} increase and are bounded above by $v_k$. Thus the scalar series
\begin{equation}\label{eq:inverseformula}
 w_k=\sum_{j=0}^\infty\mu^{-j-1}f_{k+j},\qquad k\in\N_0.
\end{equation}
converges absolutely for each $k$ and defines a sequence $w=(w_k)_{k\in\N_0}$. Taking limits in \eqref{eq:absbound} and applying the scalar triangle inequality yields
\[
 |w_k|\le\sum_{j=0}^\infty|\mu^{-j-1}f_{k+j}|\le v_k.
\]
Since $v\in Z\subset\ell_\infty$, it follows that $\sup_k|w_k|\le\norm v_\infty<\infty$. For every $h\in\N_0$ we also have
\[
 o_h(w)=\sup_{k\ge h}|w_k|\le\sup_{k\ge h}v_k=o_h(v).
\]
Consequently, \eqref{eq:solid} gives $w\in Z$ and \eqref{eq:normsolid} gives
\begin{equation}\label{eq:inversebound}
 \norm w_Z\le\norm v_Z=\norm{R_\lambda|f|}_Z
 \le\norm{R_\lambda}\norm{|f|}_Z=\norm{R_\lambda}\norm f_Z.
\end{equation}

Absolute convergence of the scalar series in \eqref{eq:inverseformula} allows us to write, for $k\in\N_0$,
\begin{align*}
 \mu w_k&=\sum_{j=0}^\infty\mu^{-j}f_{k+j}
 =f_k+\sum_{j=1}^\infty\mu^{-j}f_{k+j},\\
 w_{k+1}&=\sum_{j=0}^\infty\mu^{-j-1}f_{k+1+j}
 =\sum_{h=1}^\infty\mu^{-h}f_{k+h}.
\end{align*}
Subtracting gives $\mu w_k-w_{k+1}=f_k$ for every $k$. Hence
\begin{equation}\label{eq:rightinverse}
 (\mu I_Z-B)w=f.
\end{equation}
As $f\in Z$ was arbitrary, $\mu I_Z-B$ is surjective.

To prove injectivity, suppose $x\in Z$ and $(\mu I_Z-B)x=0$. Then $x_{k+1}=\mu x_k$ for every $k\in\N_0$, so induction gives $x_k=\mu^k x_0$. If $x_0=0$, then $x=0$. If $x_0\ne0$, the bounded sequence $x/x_0=(\mu^k)_{k\in\N_0}$ belongs to $Z$. For every $k\in\N_0$,
\[
 0<\lambda^k\le |\mu|^k=|x_k/x_0|.
\]
Thus $g=(\lambda^k)_{k\in\N_0}$ is bounded and $o_h(g)\le o_h(x/x_0)$ for all $h\in\N_0$. By \eqref{eq:solid}, $g\in Z$. Since $g_0=1$ and $Bg=\lambda g$, this contradicts the injectivity of $\lambda I_Z-B$. The case $x_0\ne0$ is impossible, proving injectivity.

Define $P_\mu:Z\to Z$ by $P_\mu f=w$, where $w$ is given by \eqref{eq:inverseformula}. The series are absolutely convergent for each coordinate, so for $f,g\in Z$ and $\alpha,\beta\in\C$,
\[
 (P_\mu(\alpha f+\beta g))_k
 =\alpha(P_\mu f)_k+\beta(P_\mu g)_k\qquad(k\in\N_0).
\]
Hence $P_\mu$ is linear, and \eqref{eq:inversebound} shows that it is bounded. Equation \eqref{eq:rightinverse} gives $(\mu I_Z-B)P_\mu=I_Z$. For any $x\in Z$,
\[
 (\mu I_Z-B)\big(P_\mu(\mu I_Z-B)x-x\big)=0.
\]
Injectivity gives $P_\mu(\mu I_Z-B)x=x$. Therefore $P_\mu$ is the bounded inverse of $\mu I_Z-B$. Consequently,
\begin{equation}\label{eq:outward}
 \lambda>0,\ \lambda\in\rho(B)\quad\Longrightarrow\quad
 \{\mu\in\C:|\mu|>\lambda\}\subseteq\rho(B).
\end{equation}
It follows from \eqref{eq:outward} and the definition of the spectral radius that $r(B)\le\lambda$.

\medskip
Suppose that $z\in\C$ satisfies $0<|z|<r(B)$. If $z\in\rho(B)$, \eqref{eq:rotation} gives $|z|\in\rho(B)$, which implies $r(B)\le |z|$, a contradiction. Therefore every $z$ with $0<|z|<r(B)$ belongs to $\sigma(B)$. If $r(B)=0$, the definition of the radius and $0\in\sigma(B)$ give $\sigma(B)=\{0\}$. If $r(B)>0$ and $|z|=r(B)$, then $z_j=(1-1/j)z\in\sigma(B)$ for $j\ge2$, and $z_j\to z$. Closedness gives $z\in\sigma(B)$. Since $0\in\sigma(B)$, the whole closed disk of radius $r(B)$ is contained in $\sigma(B)$. The definition of $r(B)$ gives the reverse inclusion.\hfill\qedsymbol

\section*{Declarations}
\noindent\textbf{Funding.} D. Pellegrino is supported by CNPq (Brazil) through Grants 406457/2023-9 (CNPq/MCTI Call 10/2023), 403964/2024-5 (MCTI/CNPq Call 16/2024) and 305807/2025-0. A. Raposo Jr. is supported by CNPq (Brazil) through Grants 406457/2023-9 and 302341/2025-0. J. Santos is supported by CNPq Grants 406457/2023-9, 403964/2024-5 and \mbox{305655/2025-6}.

\medskip
\noindent\textbf{Use of generative AI.} The authors used ChatGPT (OpenAI) as an auxiliary tool in the development of the proof of Theorem~\ref{thm:main}, particularly to explore and check arguments for the positivity of the resolvent and strategies for the explicit construction of the inverse. ChatGPT also assisted in checking the proof and in drafting and revising the manuscript. The authors are responsible for the verification of the mathematical content and approval of the final version.

\medskip
\noindent\textbf{Author contributions.} The authors will confirm their contributions and approve the final manuscript before submission.

\medskip
\noindent\textbf{Competing interests.} The authors declare that they have no competing interests.

\medskip
\noindent\textbf{Data availability.} No datasets were generated or analysed in this study.


\end{document}